\documentclass[12pt]{amsart}
\usepackage{geometry}
\usepackage[mathscr]{euscript}
\usepackage{ amssymb }
\usepackage[comma, numbers]{natbib}
\usepackage{bm}
\usepackage{enumerate}
\usepackage[english]{babel}
\usepackage{commath}
\usepackage{tikz-cd}
\usepackage{graphicx}
\usepackage [autostyle, english = american]{csquotes}
\usepackage{cancel}
\MakeOuterQuote{"}
\theoremstyle{plain}
\newtheorem{theorem}{Theorem}[section]
\theoremstyle{plain}
\newtheorem{lemma}[theorem]{Lemma}
\theoremstyle{plain}

\theoremstyle{definition}
\newtheorem{definition}[theorem]{Definition}
\theoremstyle{plain}
\newtheorem{proposition}[theorem]{Proposition}
\theoremstyle{remark}

\theoremstyle{definition}
\newtheorem{example}[theorem]{Example}
\theoremstyle{plain}

\theoremstyle{plain}

\theoremstyle{plain}
\newtheorem{question}[theorem]{Question}

\title[Coarse Lodato Proximities]{Coarse Lodato Proximities}

\author{Ivy Dey}
\address{University of Tennessee, Knoxville, USA}
\email{idey@vols.utk.edu}
\author{Arthur Hawkins}
\address{University of Tennessee, Knoxville, USA} 
\email{ahawki43@vols.utk.edu}
\author{Mitchell Loh}
\address{University of Tennessee, Knoxville, USA}
\email{mloh1@vols.utk.edu}
\author{Jeremy Siegert}
\address{University of Tennessee, Knoxville, USA} 
\email{jsiegert@vols.utk.edu}

\date{\today}

\begin{document}

\begin{abstract}
In this paper we introduce a coarse (large scale) analog of the extant Lodato proximities. We show that all coarse structures induce coarse Lodato proximities, which stands in contrast to the somewhat surprising fact that coarse structures do not always induce coarse proximities. This work further fills in the landscape of structures in general coarse geometry as well as further describes the duality (or lack thereof) between uniform geometry and coarse geometry.
\end{abstract}
\maketitle

\section{Introduction}
Coarse geometry, sometimes referred to as coarse topology, is the study of geometric properties that persist at the large scale. Originally motivated in part by the study of finitely generated groups and proper metric spaces, coarse geometry treats notions such as scale and boundedness as fundamental and focuses on properties that remain invariant when a space is viewed from increasingly large scales. In recent years, coarse properties such as asymptotic dimension, introduced in \cite{Gromov} and asymptotic property A, introduced in \cite{Yu}, have received considerable attention. In particular, aymsptotic property A has been used to establish progress on the Coarse Baum--Connes and Novikov conjectures in \cite{Yu}.\\
A broader study of coarse geometry reveals a number of structural parallels with uniform geometry. The coarse structure, introduced by Roe in \cite{Roe}, bears a striking resemblance to the definition of an entourage uniformity (see \cite{isbell}). Similarly, the large-scale structures developed by Dydak and Hoffland in \cite{Dydak} admit analogies with covering uniformities. More recently, this correspondence between coarse and uniform geometry has been extended through the introduction of coarse proximity spaces in \cite{paper1}, which provide a large-scale counterpart to small-scale proximity structures, seen in \cite{proximityspaces}. Several familiar features of small-scale proximity theory, including its applications to the characterization of compactifications, have corresponding formulations in coarse proximity theory (see \cite{coarseboundaries}). Nevertheless, the correspondence between these frameworks is not complete. In particular, as observed in \cite{paper2}, although every uniform structure induces a small-scale proximity, not every coarse structure induces a coarse proximity. This distinction motivates further investigation into the differences between coarse and uniform structures, as well as the extent to which their similarities can be developed. \\
In this paper, we further explore this correspondence by introducing a coarse analogue of the Lodato proximity, whose small-scale formulation was developed in the work of Lodato in \cite{Lodato1} and \cite{Lodato2}. Lodato proximities weaken the axioms of small-scale proximity while retaining the essential features of the notion of closeness between subsets of a space. We introduce coarse Lodato proximities as a corresponding large-scale structure, designed to capture closeness at the coarse level while imposing weaker requirements than coarse proximities. In Section 2, we review the relevant background, including coarse spaces, coarse proximities, entourage uniformities, small-scale proximities, and Lodato proximities. We discuss the relationships among these structures and identify aspects of their correspondence that remain to be explored. In Section 3, we define coarse Lodato proximities and establish our main result: every coarse structure on a set induces a coarse Lodato proximity on that set. We then develop several foundational results concerning the resulting category of coarse Lodato spaces and conclude by outlining directions for future research.

\section{Preliminary Background}

\subsection{Objects in Small-Scale Geometry}
In this section, we will introduce some properties of small-scale proximities, uniform structures, and the relation between the two. The following definition of a proximity space and subsequent basic results are as seen in \cite{proximityspaces}.
\begin{definition}
Let $X$ be a nonempty set. A binary relation $\delta$ on the power set of $X$ is called a {\bf proximity} if it satisfies the following for subsets of $X$:\\
\begin{enumerate}
\item $A\delta B\implies A,B\neq\emptyset$
\item $A\delta B\iff B\delta A$
\item $A\cap B\neq\emptyset\implies A\delta B$
\item $A\delta(B\cup C)\iff A\delta B\text{ or }A\delta C$
\item If $A\not\delta B$ then there is an $E\subseteq X$ such that $A\not\delta E$ and $(X\setminus E)\not\delta B$.  
\end{enumerate}
The pair $(X,\delta)$ is a called a {\bf proximity space}. The fifth axiom of this definition is referred to as the {\bf strong axiom}. 
\end{definition}

It's worth noting that any set $X$ with a proximity relation $\delta$ induces a closure operator on that same set (and thus a topology) via 
\[ cl(A)=\{x\in X\mid \{x\}\delta A\}.\]

We'll now look at a few examples of proximities. Firstly, metric spaces serve as our prototypical example for proximity spaces, with the notion of 'closeness' being inherited from the metric.

\begin{example}
     Let $(X,d)$ be a metric space. The binary relation $\delta$ defined on the power set of $X$ by
     \[A\delta B\iff d(A,B)=\inf\{d(x,y)\mid x\in A,\,y\in B\}=0\]
     is called the {\bf metric proximity} on $X$.
\end{example}

We can also define proximities using closure operators in $T_1$ topological spaces: 

\begin{example}
    Let $X$ be a normal $T_1$ topological space, and define the binary relation $\delta$ on $2^X$ by
    \[ A\delta B\iff cl(A)\cap cl(B)\neq\emptyset.\]
    Then, $\delta$ is a proximity on $X$.
\end{example}

\begin{example}
    Let $X$ be a nonempty set. The binary relation $\delta$ defined on $2^X$ by 
    \[ A\delta B\iff A\cap B\neq\emptyset\]
    is a proximity called the \textbf{discrete proximity} on $X$.
\end{example}

Now that the standard proximities have been discussed, we introduce the notion of a Lodato proximity space as defined in \cite{NaimpallyBook}.

\begin{definition}
Let $X$ be a nonempty set. A binary relation $\alpha$ on the power set of $X$ is called a {\bf Lodato proximity} (or a {\bf Leader Lodato proximity}) if it satisfies the following:\\
\begin{enumerate}
\item $A\alpha B\implies A,B\neq\emptyset$
\item $A\alpha B\iff B\alpha A$
\item $A\cap B\neq\emptyset\implies A\alpha B$
\item $A\alpha(B\cup C)\iff A\alpha B\text{ or }A\alpha C$
\item If $A\alpha B$ and $\{b\}\alpha C$ for all $b\in B$, then $A\alpha C$. 
\end{enumerate}
The pair $(X,\alpha)$ is called a {\bf Lodato proximity space} (or a {\bf Leader Lodato proximity space}). The fifth axiom is called the {\bf Lodato axiom}. 
\end{definition}

This definition of a Lodato proximity space can be understood as a weakening of the standard proximity space, with the strong axiom simply being replaced by the Lodato axiom. Unsuprisingly, every proximity space is simultaneously a Lodato proximity space, shown in \cite{NaimpallyBook}.

With these two proximity structures well-established, we may now introduce the uniform structure as described in any of \cite{isbell},\cite{NaimpallyBook}, \cite{proximityspaces}.

\begin{definition}
Let $X$ be a nonempty set. A nonempty collection $\mathcal{E}$ of subsets of $X\times X$ is called an {\bf entourage uniformity} on $X$ whose elements are called {\bf entourages} if it satisfies the following:
\begin{enumerate}\label{uniform space definition}
\item For all $E\in\mathcal{E}$, $\Delta\subseteq E$ where $\Delta=\{(x,x)\mid x\in X\}$.
\item If $E\in\mathcal{E}$ and $E\subseteq F$, then $F\in\mathcal{E}$.
\item If $E,F\in\mathcal{E}$, then $(E\cap F)\in\mathcal{E}$.
\item For all $E\in\mathcal{E}$ there is an $F\in\mathcal{E}$ such that $(F\circ F)\subseteq E$ where $F\circ F=\{(x,z)\mid \exists y\in X,\,(x,y),(y,z)\in F\}$.
\item If $E\in\mathcal{E}$, then $E^{-1}\in\mathcal{E}$ where $E^{-1}=\{(y,x)\mid (x,y)\in E\}$. 
\end{enumerate}
\noindent
An ordered pair $(X,\mathcal{E})$ where $X$ is a nonempty set and $\mathcal{E}$ is an entourage uniformity on $X$ is called a {\bf uniform space}. 
\end{definition}

To justify viewing the entourages of a uniformity as a sort of radii is upon defining balls in a uniform space. If $(X,\mathcal{E})$ is a uniform space, $x\in X$, and $E\in\mathcal{E}$, the $E$-{\bf ball} centered at $x$, denoted $E[x]$ is the set

\[E[x]=\{y\in X\mid (x,y)\in E\}\]

In the case of the metric uniformity $\mathcal{E}_{d}$ on a metric space $(X,d)$ the $E_{\epsilon}$-balls centered on a point $x\in X$ is simply the open metric balls of radius $\epsilon$ centered on $x$. As could perhaps be expected, a uniformity on a set induces a topology on that set. We'll now look at a couple of examples of entourage uniformities.

\begin{example}
    Let $(X,d)$ be a metric space. Define $\mathcal{E}_{d}$ to be the collection of all subsets of $X\times X$ that are supersets of sets of the form for $\epsilon>0$:

    \[E_{\epsilon}=\{(x,y)\in X\times X\mid d(x,y)<\epsilon\}\]

    The resulting uniformity is simply called the {\bf metric uniformity}
\end{example}

\begin{example}
Let $G$ be a topological group. For every open set containing the identity $e$ define 
\[E_{U}=\{(x,y)\in G\times G\mid xy^{-1}\in U\}\]

The collection of sets $E_{U}$ generates a uniformity on $G$.
\end{example}

One key fact which has gone thusfar unmentioned is that every entourage uniformity induces a proximity relation. If $(X,\mathcal{E})$ is a uniform space, we can define the \textbf{induced proximity relation}, $\delta_\mathcal{E}$, via the following: 
\[A\delta_{\mathcal{E}}B\iff \forall E\in\mathcal{E},\,(A\times B)\cap E\neq\emptyset\]

We will soon see that coarse spaces are not so well-behaved.

\subsection{Objects in Coarse Geometry}
In this section, we introduce a few fundamental objects in coarse geometry, including bornologies, coarse structures, and coarse proximities.

\begin{definition}
Let $X$ be a set. A nonempty collection $\mathcal{B}$ of subsets of $X$ is called a {\bf bornology} if it satifies the following:\\
\begin{enumerate}
\item For all $x\in X$, $\{x\}\in\mathcal{B}$
\item If $B_{1},B_{2}\in\mathcal{B}$, then $(B_{1}\cup B_{2})\in\mathcal{B}$.
\item If $B_{1}\in\mathcal{B}$ and $B_{2}\subseteq B_{1}$, then $B_{2}\in\mathcal{B}$.

\end{enumerate}
\end{definition}
The elements of a bornology are to be thought of as bounded sets.

The next structure from coarse geometry which we will discuss is the coarse proximity space. Introduced in \cite{paper1}, these structures capture the notion of unbounded subsets being "close" at the large scale.

\begin{definition}
Let $X$ be a nonempty set equipped with a bornology $\mathcal{B}$. A binary relation ${\bf b}$ on the power set of $X$ is called a {\bf coarse proximity} if it satisfies the following:\\
\begin{enumerate}
    \item $A{\bf b}C\implies A,C\notin\mathcal{B}$
    \item $A{\bf b}C\iff C{\bf b}A$
    \item $A\cap C\notin\mathcal{B}\implies A{\bf b}C$
    \item $A{\bf b}(C\cup D)\iff A{\bf C}\text{ or }A{\bf b}D$
    \item If $A\not{\bf b}C$ then there is an $E\subseteq X$ such that $A\not{\bf b}E$ and $(X\setminus E)\not{\bf b}C$
\end{enumerate}
The triple $(X,\mathcal{B},{\bf b})$ is called a {\bf coarse proximity space}. The fifth axiom in this definition is called the {\bf strong axiom}. 
\end{definition}

Note that coarse proximities are almost definitionally equivalent to small-scale proximities, with the requirement of nonemptiness being replaced by the notion of boundedness. Next, we'll look at a few examples of coarse proximities.

\begin{example}
Let $(X,d)$ be a metric space equipped with its metric bornology. For unbounded sets $A,C\subseteq X$ define

\[A{\bf b}C\iff \inf\{d(A\setminus B,C\setminus B)\mid B\in\mathcal{B}\}<\infty\]

This is called the {\bf metric coarse proximity} on $X$.

\end{example}

The other primary example of a coarse proximity comes from compactifications of proper metric spaces.

\begin{example}

Let $(X,d)$ be a proper metric space (where proper here means that every closed and bounded subset is compact) and $\overline{X}$ a compactification of $X$. Identify $X$ as a dense subset of $\overline{X}$. Equip $X$ with its metric bornology and for unbounded sets $A,C$ in $X$ define

\[A{\bf b}C\iff (cl_{\overline{X}}(A)\setminus A)\cap(cl_{\overline{X}}(C)\setminus C)\neq\emptyset\]

\end{example}

This particular class of examples is important as they can used to classify boundaries of compactifications as shown in \cite{coarseboundaries}.

One of the primary structures studied in coarse geometry is the coarse structure, introduced by Roe in \cite{Roe}. It is defined as follows:

\begin{definition}\label{coarse structure def}
Let $X$ be a nonempty set. A nonempty collection $\mathcal{E}$ of subsets of $X\times X$, whose elements are called {\bf controlled sets}, is called a {\bf coarse structure} provided it satisfies the following axioms:
\begin{enumerate}
\item $\Delta\in\mathcal{E}$ where $\Delta=\{(x,x)\mid x\in X\}$
\item If $E\in\mathcal{E}$ and $F\subseteq E$, then $F\in\mathcal{E}$.
\item If $E\in\mathcal{E}$, then $E^{-1}\in\mathcal{E}$ where $E^{-1}=\{(y,x)\mid (x,y)\in E\}$.
\item If $E,F\in\mathcal{E}$, then $(E\circ F)\in\mathcal{E}$, where $E\circ F=\{(x,z)\mid \exists y,\,(x,y)\in E,\,(y,z)\in F\}$
\item If $E,F\in\mathcal{E}$, then $(E\cup F)\in\mathcal{E}$. 
\end{enumerate}
An ordered pair $(X,\mathcal{E})$ where $X$ is a nonempty set and $\mathcal{E}$ is a coarse structure on $X$ is called a {\bf coarse space}.
\end{definition}

Much like uniform spaces, the prototypical example of a coarse space arises from metric spaces.

\begin{example}
    Let $(X,d)$ be a metric space. For each $\epsilon>0$ define $E_{\epsilon}$ to be the following subset of $X\times X$:

\[E_{\epsilon}=\{(x,y)\in X\times X\mid d(x,y)\leq\epsilon\}\]

The set $\mathcal{E}$ made up of the sets $E_{\epsilon}$ and their subsets if a coarse structure on $X$ called the {\bf metric coarse structure} on $X$.
\end{example}

A more specific example of a coarse structure coming from metric spaces is the coarse structure induced by finitely generated groups.

\begin{example}
Let $G$ be an infinite group with finite generating set $S$. For an element $g\in G$ denote by $|g|$ the minimal word length of $g$ using the generators from $S$. A left invariant proper metric on $G$ is defined by

\[d(g_{1},g_{2})=|g_{1}g_{2}^{-1}|\]

Specifically, this metric is on the vertices of the Cayley graph of the group induced by the generating set $S$. Below is picture the Cayley graph for the free group on two elements.

\begin{center}
\includegraphics{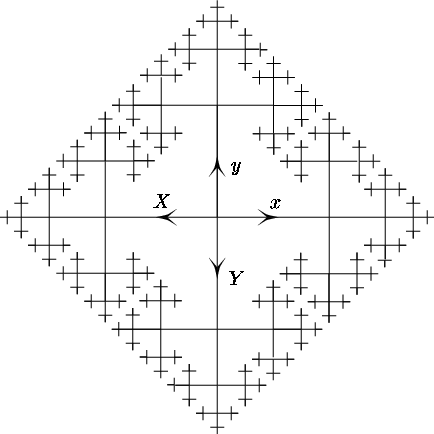}
\end{center}

\end{example}

One important fact about coarse structures is that they induce bornologies.

\begin{definition}
Let $(X,\mathcal{E})$ be a (coarsely connected) coarse space. Define $\mathcal{B}$ to be the collection of all subsets $B\subseteq X$ for which $B\times B$ is an element of $\mathcal{E}$. This is the {\bf bornology induced by the coarse structure} $\mathcal{E}$.
\end{definition}

Similarly to uniform spaces, one might hope that coarse spaces induce coarse proximities (using the bornology induced by the coarse structure) with the natural relation
\[ A{\bf b} C\iff\exists E\in\mathcal{E},\forall B\in\mathcal{B}, (A\setminus B)\times (C\setminus B)\neq\emptyset.\]

However, it was shown by the second author and Grzegrzolka in \cite{paper2} that this relation induces a coarse proximity if and only if the underlying space is coarsely connected and normal. With all relevant structures discussed, we may now introduce the coarse Lodato proximity.

\section{Coarse Lodato Proximities}

\begin{definition}
Let $X$ be a nonempty set equipped with a bornology $\mathcal{B}$. A binary relation $\sim$ on $2^{X}$ is called a {\bf coarse Lodato proximity} (or simply a CLO-proximity) if it satisfies the following:\\
\begin{enumerate}
\item If $A,C\subseteq X$ and $A\sim C$ then $A,C\notin\mathcal{B}$.
\item For all $A,C\subseteq X$, $A\sim C$ if and only if $C\sim A$.
\item If $A,C\subseteq X$ and $(A\cap C)\notin\mathcal{B}$, then $A\sim C$.
\item If $A,C,D\subseteq X$ then $A\sim(C\cup D)$ if and only if either $A\sim C$ or $A\sim D$. 
\item If $A,C,D\subseteq X$, $A\sim C$, and $E\sim D$ for all $E\subseteq C$ such that $E\notin\mathcal{B}$, then $A\sim D$. 
\end{enumerate}

A triple $(X,\mathcal{B},\sim)$ where $X$ is a nonempty set, $\mathcal{B}$ is a bornology on that set, and $\sim$ is a CLO-proximity as described is called a {\bf coarse Lodato proximity space} (or simply a CLO-proximity space). \end{definition}

In the above definition we will refer to axiom $(5)$ as the {\bf Coarse Lodato axiom}. In the same nature as the small-scale, the first four coarse Lodato proximity axioms correspond exactly to the coarse proximity axioms, with the fifth axiom being a weakening of the original.

We'll now take a look at a few rudimentary examples of coarse Lodato proximity spaces. 

\begin{example}
    Let $(X,\mathcal{B})$ be any nonempty set equipped with a bornology and define $A\sim B$ if and only if $A$ and $B$ are both unbounded. The relation $\sim$ is a CLO-proximity on $(X,\mathcal{B})$ that we may call the {\bf trivial} or {\bf one-point} CLO-proximity.
\end{example}

\begin{example}
    Let $(X,\mathcal{B})$ be any nonempty set equipped with a bornology and define a relation $\sim$ on the power set of $X$ by $A\sim B$ if and only if $A\cap B$ is unbounded. Then $\sim$ is a CLO-proximity that we call the {\bf discrete} CLO-proximity.
\end{example}

One helpful example of a CLO-proximity is inspired by the Freudenthal compactification, which informally speaking tracks the "spines" of a space. More formally,

\begin{example}
Let $X$ be a topological space and $A$ and $B$ two subsets of $X$. We say that $A$ and $B$ are {\bf separated by a compact set} if there is a compact set $K\subseteq X$ and open sets $U_{1},U_{2}\subseteq X$ such that\\
\begin{enumerate}
\item $X\setminus K=U_{1}\cup U_{2}$,
\item $U_{1}\cap U_{2}=\emptyset$,
\item $A\subseteq U_{1}$ and $B\subseteq U_{2}$
\end{enumerate}

Given a locally compact Hausdorff space $X$, let $\mathcal{B}$ be the bornology of all subsets of $X$ with compact closure and define the {\bf Freudenthal coarse (Lodato) proximity} $\sim$ by defining $A\sim C$ for unbounded sets provided for all bounded $B\in\mathcal{B}$, $A\setminus B$ and $C\setminus B$ can not separated by a compact set. In the provided image, closeness will act as an equivalence relation with three classes.
\end{example}

\begin{center}
\includegraphics[width=0.5\textwidth]{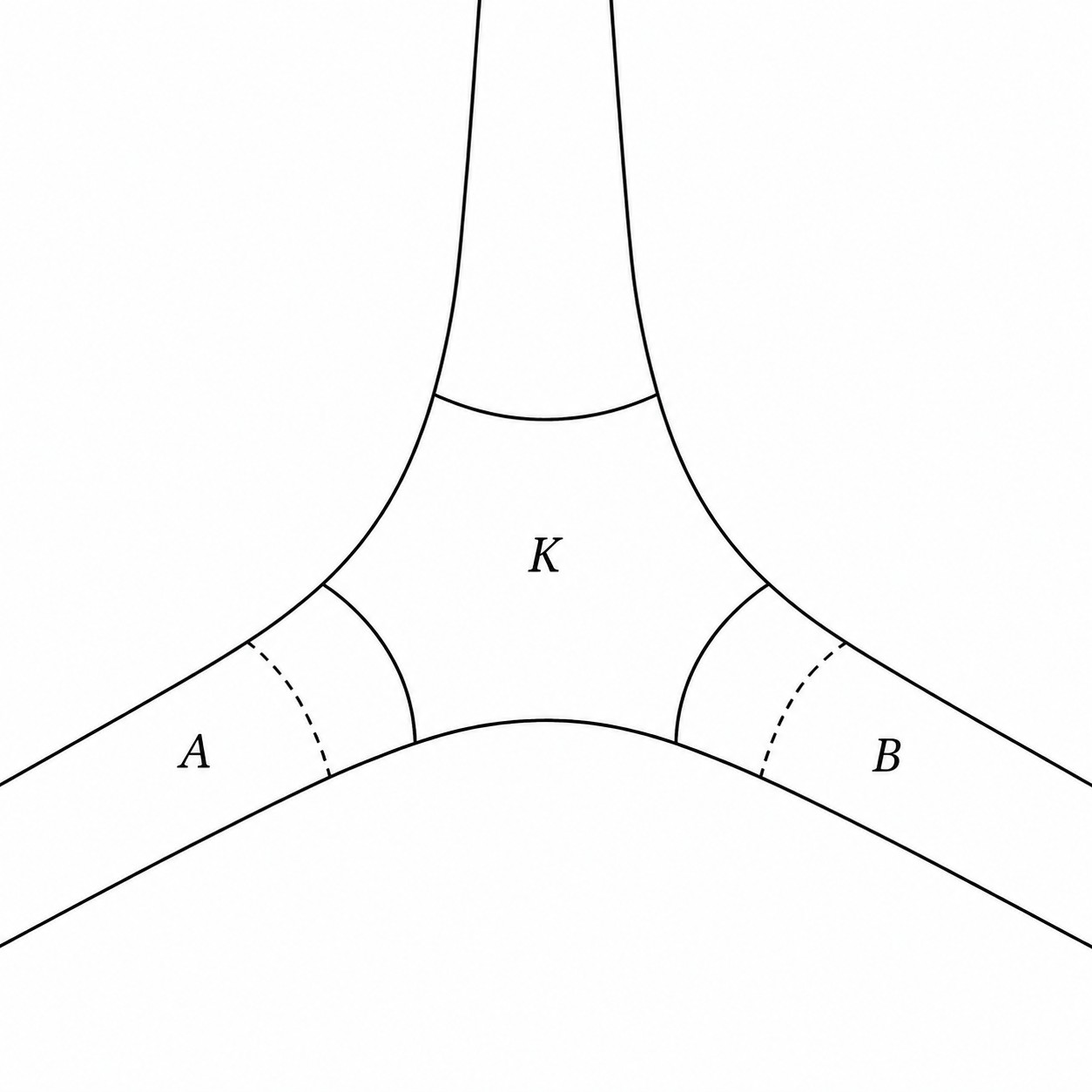}
\end{center}

We now prove a key theorem; that every coarse structure on a set induces a coarse Lodato proximity on that set.

\begin{theorem}\label{main theorem}
Let $(X,\mathcal{E})$ be a (coarsely connected) coarse space and $\mathcal{B}$ the induced bornology. Define a binary relation $\sim$ on $2^{X}$ by

\[A\sim C\iff\exists E\in\mathcal{E},\,\forall B\in\mathcal{B},\,((A\setminus B)\times(C\setminus B))\cap E\neq\emptyset\]

Then $\sim$ is a CLO-proximity, making $(X,\mathcal{B},\sim)$ a CLO-proximity space.
\end{theorem}

\begin{proof} 
We prove that $\sim$ satisfies all five axioms of a CLO-proximity.
\begin{enumerate}
\item
By way of contradiction, assume $A\sim C$ and that either $A\in\mathcal{B}$ or $C\in\mathcal{B}$. Without loss of generality, let $A\in\mathcal{B}.$ Since $A\sim C$, $\exists E\in\mathcal{E},\forall B\in\mathcal{B},\\((A\setminus B)\times (C\setminus B))\cap E\neq\emptyset.$ Since this must hold for all $B\in\mathcal{B}$, it must hold for $B=A.$ Thus, we have that there must be an  $E\in\mathcal{E}$ such that $((A\setminus A)\times(C\setminus A))\cap E=\emptyset\cap E\neq\emptyset.$ However, $\emptyset\cap E=\emptyset$ for all $E\in\mathcal{E}.$ This is a contradiction, so we conclude that $A\sim C$ implies $A\notin\mathcal{B}$ and $C\notin\mathcal{B}.$\\
\vspace{\baselineskip}
\item Assume $A\sim C$. Then by the definition of $\sim$ we have that there is an $(x,y)\in ((A\setminus B)\times(C\setminus B))\cap E.$ 
By axiom $(3)$ of Definition \ref{coarse structure def} there is an entourage $E^{-1}\in\mathcal{E}$ such that $(x,y)\in E$ implies $(y,x)\in E^{-1}.$ Clearly, $(x,y)\in((A\setminus B)\times(C\setminus B))$ implies $(y,x)\in((C\setminus B)\times (A\setminus B)).$ We thus have $(y,x)\in E^{-1}$ and $(y,x)\in((C\setminus B)\times (A\setminus B))$, so if $F=E^{-1}$ we have that for all $B\in\mathcal{B}$, $F\in\mathcal{E}$ is such that $((C\setminus B)\times(A\setminus B))\cap F\neq\emptyset.$ Thus, $C\sim A$. We thus conclude $A\sim C$ implies $C\sim A.$ By symmetry, $C\sim A$ implies $A\sim C$. We thus have $A\sim C$ if and only if $C\sim A.$\\
\vspace{\baselineskip}
\item Assume $(A\cap C)\notin\mathcal{B}.$ Let $B\in\mathcal{B}.$ Then $(A\cap C)\setminus B\neq\emptyset.$ That is, there is $x_B$ such that $x_B\in(A\setminus B)$ and $x_B\in(C\setminus B).$ Consider $\Delta\in\mathcal{E},$ where $\Delta=\{(x,x)\mid x\in X\}.$ Since $(x_B,x_B)\in\Delta$, we have that $((A\setminus B)\times(C\setminus B))\cap\Delta\neq\emptyset.$ Since $B\in\mathcal{B}$ was arbitrary, we conclude that $A\sim C.$\\
\vspace{\baselineskip}
\item $(\implies)$ By way of contrapositive, assume $A\cancel{\sim}C$ and $A\cancel{\sim}D.$ Let $E\in\mathcal{E}.$ Since $A\cancel{\sim}C$ and $A\cancel{\sim}D,$ then $\exists B_C,B_D\in\mathcal{B}$ such that $((A\setminus B_C)\times(C\setminus B_C))\cap E=\emptyset$ and $((A\setminus B_D)\times(D\setminus B_D))\cap E=\emptyset.$ Let $B=B_C\cup B_D.$ Since $B_C,B_D\in\mathcal{B}$, $B_C\cup B_D=B\in\mathcal{B}.$ Then $((A\setminus B)\times((C\cup D)\setminus B))\cap E=\emptyset$. Since $\forall E\in\mathcal{E},\exists B\in\mathcal{B}$ such that $((A\setminus B)\times((C\cup D)\setminus B))\cap E=\emptyset,$ we have $A\cancel{\sim}(C\cup D).$ By our contrapositive hypothesis, we conclude $A\sim (C\cup D)\implies A\sim C$ or $A\sim D.$\\
$(\impliedby)$ Without loss of generality, assume $A\sim C.$ Let $B\in\mathcal{B}.$ Then $\exists E\in\mathcal{E},((A\setminus B)\times (C\setminus B))\cap E\neq\emptyset.$ Clearly, $((A\setminus B)\times(C\setminus B))\subseteq\\ ((A\setminus B)\times (C\cup D\setminus B)).$ Thus, if $((A\setminus B)\times (C\setminus B))\cap E\neq\emptyset,$ we must also have $((A\setminus B)\times((C\cup D)\setminus B))\cap E\neq\emptyset.$ Since $B\in\mathcal{B}$ was arbitrary, we conclude $A\sim (C\cup D).$
\vspace{\baselineskip}
\item Let $A,B,D\subseteq X$ and let $B\in\mathcal{B}.$ Assume $A\sim C$ and $\forall F\subseteq C$ such that $F\notin\mathcal{B},$ we have $F\sim D.$ Since $A\sim C,\exists E_1\in\mathcal{E}$ such that $((A\setminus B)\times(C\setminus B))\cap E_1\neq\emptyset.$ That is, $(x_B,y_B)\in ((A\setminus B)\times(C\setminus B))\cap E_1.$ Define $F=\{y_B\in C\mid(x_B,y_B)\in ((A\setminus B)\times(C\setminus B))\cap E_1\}.$ We have that $F\notin\mathcal{B}.$ To see this, assume by way of contradiction that $\hat{B}\in\mathcal{B}$ and $F\subseteq\hat{B}.$ Then, since $E_1$ witnesses $A\sim C,$ we have $(A\setminus\hat{B})\times(C\setminus\hat{B})\cap E_1\neq\emptyset.$ That is, $(x_{\hat{B}},y_{\hat{B}})\in(A\setminus\hat{B}) \times(C\setminus\hat{B})\cap E_1.$ It follows by definition that $x_{\hat{B}}\in F$, and so we must have $y_{\hat{B}}\in\hat{B}.$ However, $y_{\hat{B}}\in C\setminus\hat{B}$, a contradiction! Hence, since $F$ cannot be contained in a bounded set, we have $F\notin\mathcal{B},$ and so by assumption, $F\sim D.$ Thus, $\exists E_2\in\mathcal{E}$ such that $((F\setminus B)\times(D\setminus B))\cap E_2\neq\emptyset.$ i.e. there is some $(z_B,d_B)\in((F\setminus B)\times(D\setminus B))\cap E_2.$ Define $E=E_1\circ E_2=\{(x,y)\mid \exists z\in X, (x,z)\in E_1,(z,y)\in E_2\}.$ Since $z_B\in F,$ by construction, we must have $\exists x^*\in A$ such that $(x^*,z_B)\in (A\setminus B)\times(C\setminus B)\cap E_1.$ Since $(x^*,z_B)\in E_1$ and $(z_B,d_B)\in E_2,$ we have that $(x^*,d_B)\in E_1\circ E_2=E.$ Clearly, we also have $x^*\in(A\setminus B)$ and $d_B\in(D\setminus B).$ Hence, $(x^*,d_B)\in(A\setminus B)\times(D\setminus B)\cap E.$ In particular, $\exists E\in\mathcal{E}$ such that $(A\setminus B)\times(D\setminus B)\cap E\neq\emptyset.$ Since $B\in\mathcal{B}$ was arbitrary, we conclude $A\sim D.$ \\
\end{enumerate} 
\end{proof} 
We call the CLO-proximity structure described above the {\bf CLO-proximity induced by the coarse structure} $\mathcal{E}$.\\

One might expect that, similarly to the small-scale, every coarse proximity is also a Lodato coarse proximity, and indeed that is the case:

\begin{theorem}\label{coarse proximity induces Lodato}
Let $(X,\mathcal{B},{\bf b})$ be a coarse proximity space. Then ${\bf b}$ is also a coarse Lodato proximity.
\end{theorem}
\begin{proof}
The defining axioms of a coarse proximity and those of coarse Lodato proximities are same up to the strong axiom and the coarse Lodato axiom. It will suffice to show that coarse proximity relations satisfy the coarse Lodato axiom.
\vspace{\baselineskip}

Assume $A\textbf{b}C$ and for all $F\subseteq C$ such that $F\notin\mathcal{B}$ we have $F\textbf{b}D,$ and assume by way of contradiction that $A\bar{\textbf{b}}D.$ Then, $\exists G\subseteq X$ such that $A\bar{\textbf{b}}G$ and $(X\setminus G)\bar{\textbf{b}}D.$ Since all unbounded subsets of $C$ are close to $D$, we must have that $C$ itself satisfies $C\textbf{b}D.$ We must then have $C\subseteq G$ up to a bounded set. To see this, if $H\subseteq(X\setminus G)$ satisfied $H\textbf{b}D$, then we would have $D\textbf{b}(X\setminus G)$, which is not the case. Thus, since $A\textbf{b}C$ and $C\subseteq G$, we have $A\textbf{b}G$, a contradiction! By our contradiction hypothesis, we conclude $A\textbf{b}D.$ Thus, the coarse proximity relation ${\bf b}$ satisfies the coarse Lodato axiom and is therefore a coarse Lodato proximity relation.
\end{proof}

We can now introduce another relation which helps us define the categorical properties of coarse Lodato proximity spaces.

\begin{definition}\label{HD distance relation}
Let $(X,\mathcal{B},\sim)$ be a CLO-proximity space. Define a binary relation $\phi$ on $2^{X}$ by setting $A\phi C$ if and only if the following two conditions hold:\\
\begin{enumerate}
\item For all unbounded $A^{\prime}\subseteq A$, $A^{\prime}\sim C$.
\item For all unbounded $C^{\prime}\subseteq C$, $C^{\prime}\sim A$
\end{enumerate}
\end{definition}

If $X$ is a metric space, then $\phi$ is an already well-known relation:

\begin{example}
If $(X,d)$ is a metric space equipped with the metric CLO-structure, then the relation $\phi$ above is the relation of having finite Hausdorff distance. That is, $A\phi C$ if and only if there is some $M\in\mathbb{N}$ for which $C\subseteq B(A,M)$ and $A\subseteq B(C,M)$.
\end{example}

\begin{proposition}\label{weakasr}
Let $(X,\mathcal{B},\sim)$ be a CLO-proximity space and let $\phi$ be the binary relation in Definition \ref{HD distance relation}. Then the following hold:\\
\begin{enumerate}
\item For all $B_{1},B_{2}\in\mathcal{B}$ we have $B_{1}\phi B_{2}$
\item If $A\phi C$, then $C\sim D$ if and only if $A\sim D$.
\item If $A_{1}\phi C_{1}$ and $A_{2}\phi C_{2}$ then $(A_{1}\cup A_{2})\phi(C_{1}\cup C_{2})$
\end{enumerate}
\end{proposition}
\begin{proof}
$(1)$ As bounded sets do not have unbounded subsets it is vacuously true that $B_{1}\phi B_{2}$ for all bounded subsets $B_{1}$ and $B_{2}$.
\vspace{\baselineskip}

$(2)$ Let $A,C$ be given with $A\phi C$ and let $D\subseteq X$ be given such that $D\phi A$. We wish to show that $D\phi C$. If any of these sets are bounded, then they all must be bounded and the desired result is clear. Assume then that all are unbounded. Let $D^{\prime}\subseteq D$ be an unbounded set. Because $D\phi A$ we have that $D^{\prime}\sim A$ and because $A\phi C$ we have that $A^{\prime}\sim C$ for all unbounded $A^{\prime}\subseteq A$. Then, by the Coarse Lodato axiom we have that $D^{\prime}\sim C$. This same argument can be used to show that if $C^{\prime}\subseteq C$ is unbounded, then $C^{\prime}\sim D$. We then have that $D\phi C$.
\vspace{\baselineskip}

$(3)$ This is a simple consequence of the union axiom of the definition of CLO-proximities.
\end{proof}

\begin{definition}\label{CLO proximity maps}
Let $(X,\mathcal{B}_{X},\sim_{X})$ and $(Y,\mathcal{B}_{Y},\sim_{Y})$ be CLO-proximity spaces. We call a function $f:X\rightarrow Y$ a {\bf coarse Lodato proximity map} (or simply a CLO-proximity map) if the following are satisfied:\\
\begin{enumerate}
    \item For all $B\in\mathcal{B}_{X}$, $f(B)\in\mathcal{B}_{Y}$.
    \item If $A\sim_{X}C$ then $f(A)\sim_{Y}f(C)$
\end{enumerate}

We call two CLO-proximity maps $f,g:X\rightarrow Y$ {\bf close} if for all $A\subseteq X$ we have $f(A)\phi_{Y}g(A)$ where $\phi_{Y}$ is the binary relation on $2^{Y}$ as described in Definition \ref{HD distance relation}.
\end{definition}

\begin{proposition}
\begin{enumerate}
    \item The closeness relation on CLO-proxiimity maps is an equivalence relation.
    \item A composition of CLO-proximity maps is again a CLO-proximity map.
    \item Let $f:X\rightarrow Y$ and $g:Y\rightarrow Z$ be CLO-proximity maps and denote their closeness classes by $[f]$ and $[g]$. Then for all $f^{\prime}\in [f]$ and $g^{\prime}\in[g]$ we have that $g^{\prime}\circ f^{\prime}$ is close to $g\circ f$. That is saying $[g]\circ [f]=[g\circ f]$ makes sense.
\end{enumerate}
\end{proposition}
\begin{proof}
$(1)$ Let $f:(X,\mathcal{B}_{X},\sim_{X}):\rightarrow (Y,\mathcal{B}_{Y},\sim_{Y})$ and $g:(Y,\mathcal{B}_{Y},\sim_{Y})\rightarrow(Z,\mathcal{B}_{Z},\sim_{Z})$ be coarse Lodato proximity maps. Let $B\in\mathcal{B}_{X}$ be given. Then $f(B)\in\mathcal{B}_{Y}$ because $f$ is a coarse Lodato proximity map. Similarly $g(f(B))\in\mathcal{B}_{Z}$ as $g$ is a coarse Lodato proximity map.
\vspace{\baselineskip}

$(2)$ If $A,C\subseteq X$ are such that $A\sim_{X}C$, then because $f$ is a coarse Lodato proximity map we have that $f(A)\sim_{Y}f(C)$. Again, as $g$ is a coarse Lodato proximity map, we have that $g(f(A))\sim_{Z}g(f(A))$. Therefore $g\circ f$ is a coarse Lodato proximity map. 
\vspace{\baselineskip}

$(3)$ Let $f:X\rightarrow Y$ and $g:Y\rightarrow Z$ be coarse Lodato proximity maps as above. Let $f^{\prime}\in [f]$ and $g^{\prime}\in[g]$. We wish to show that $g^{\prime}\circ f^{\prime}$ is close to $g\circ f$. We then let $A\subseteq X$ be unbounded. As $f$ and $f^{\prime}$ are close we have that $f(A)\phi_{Y}f^{\prime}(A)$. We then need to show that $g(f(A))\phi_{Z}g^{\prime}(f^{\prime}(A))$. Consider an unbounded set $D\subseteq g(f(A))$, then $D^{\prime}:=g{-1}(D)\cap f(A)$ is an unbounded subset of $f(A)$. Because $f(A)\phi_{Y}f^{\prime}(A)$ we have that $D^{\prime}\sim_{Y}f^{\prime}(A)$, then because $g$ is a coarse Lodato proximity we have that $g(D^{\prime})=D$ is such that $D\sim_{Y}g(f^{\prime}(A))$. Then, because $g$ is close to $g^{\prime}$ we have that $g(f^{\prime}(A))\phi_{Z}g^{\prime}(f^{\prime}(A))$, and so by $(2)$ of Proposition \ref{weakasr} we have that $D\sim_{Z}g^{\prime}(f^{\prime}(A))$. By a similar argument we can show that if $D$ had been an unbounded subset of $g^{\prime}(f^{\prime}(A))$ instead we would have had $D\sim_{Z}g(f(A))$. Therefore $g\circ f$ is close to $g^{\prime}\circ f^{\prime}$.

\end{proof}

A small, but useful, result whose proof can be seen in the argument above is the following.

\begin{lemma}
If $f,g:X\rightarrow Y$ are close coarse Lodato proximity map between CLO-spaces and $A,C\subseteq X$ are such that $A\phi_{X}C$, then $f(A)\phi_{Y}g(C)$.
\end{lemma}
 
Our establishment of coarse Lodato proximity spaces and these basic properties of coarse Lodato proximity maps gives rise to the following:

\begin{theorem}
There is a category {\bf CLOprox} whose objects are coarse Lodato proximity spaces, and whose morphisms are closeness classes of coarse Lodato proximity maps.

\end{theorem}

Theorem \ref{coarse proximity induces Lodato} tells us that every coarse proximity relation on a set is also a coarse Lodato proximity on the same set. Definition \ref{CLO proximity maps} is, up to changing out $\sim$ for ${\bf b}$ the definition of a coarse proximity map. It is not difficult to see that two coarse proximity maps being close implies that they are also close as coarse Lodato proximity maps. There is then an obvious functor $F:{\bf CRSprox}\rightarrow{\bf CLOprox}$ from the category of coarse proximity spaces with closeness classes of coarse proximity maps to the category of CLO-proximity spaces and closeness classes of coarse Lodato proximity maps. One relationship that is already established is the following:

\begin{theorem}
There is a coarse Lodato proximity space $(X,\mathcal{B},\sim)$ whose CLO-proximity relation is not simultaneously a coarse proximity relation.
\end{theorem}
\begin{proof}
By Theorem \ref{main theorem} we have that every coarse structure on a set $X$ induces a CLO-proximity relation on that same set. In \cite{paper2} it is shown that a coarse structure induces a coarse proximity relation if and only if it is "coarsely normal" (defined in \cite{paper2}). Proposition $7.1$ of \cite{thomasextension} and example $3.25$ of \cite{paper2} describes a coarse structure that is not coarsely normal. This coarse structure then does not induce a coarse proximity, but does induce a CLO-proximity. This CLO-proximity is necessarily not simultaneously a coarse proximity. 
\end{proof}

Then, the functor that sends a coarse proximity space to its corresponding CLO-proximity structure does not map onto every object of {\bf CLOprox}, but we could ask how it acts on the morphisms of these categories. In particular we ask whether or not this functor is full and/or faithful.

\begin{question}
    If $f:X\rightarrow Y$ is a coarse Lodato proximity map between coarse proximity spaces, is there a coarse proximity map $g:X\rightarrow Y$ that is close to $f$ (when both are viewed as coarse Lodato proximity maps)?
\end{question}

\begin{question}
    If $f,g:X\rightarrow Y$ are coarse proximity maps that are not close, do they remain not close as coarse Lodato proximity maps?
\end{question}

\bibliographystyle{abbrv}
\bibliography{Boundaries_of_coarse_proximity_spaces_1}{}

\end{document}